\documentclass[11pt]{article}
\usepackage{setspace}
\usepackage{amsmath} 
\usepackage{amssymb}
\usepackage{latexsym}
\usepackage{xcolor}
\usepackage{fancyhdr}
\allowdisplaybreaks 

 \usepackage{comment}

\def\XXint#1#2#3{{\setbox0=\hbox{$#1{#2#3}{\int}$} 
\vcenter{\hbox{$#2#3$}}\kern-.5\wd0}}   

 \numberwithin{equation}{section}
\newtheorem{theorem}[equation]{Theorem}
\newtheorem{proposition}[equation]{Proposition}
\newtheorem{definition}[equation]{Definition}

\newtheorem{lemma}[equation]{Lemma}

\title{Green identities for H\"{o}lder continuous vector fields. A nonvariational approach.
 } 
 
\author{  
Massimo Lanza de Cristoforis
\\
Dipartimento di Matematica `Tullio Levi-Civita', 
\\
Universit\`a degli Studi di Padova, 
\\
Via Trieste 63, Padova 35121, 
Italy. 
\\
E-mail: mldc@math.unipd.it   }

\date{\ }

\begin{document}
 \maketitle

\noindent
{\bf Abstract:}  We prove the validity of the Green identities and of  integral representation formulas for vector valued  
 H\"older continuous vector fields  which  may  not have a classical normal derivative at the boundary points of $\Omega$ and  that may have an infinite Dirichlet integral around the boundary of $\Omega$.
 
 \vspace{\baselineskip}
 
 \noindent
{\bf Keywords:}  Green Identities, integral representation formulas, H\"{o}lder spa\-ces, Schauder spaces with negative exponent.

\par
\noindent   
{{\bf 2020 Mathematics Subject Classification:}} 31B10,  35J05,  35Q60

 \section{Introduction} The role of the Green identities for vector fields in the analysis
 of the vector Helmholtz equation and of the Maxwell Equations is well known
 (cf. \textit{e.g.}, Colton and Kress \cite{CoKr92}, Kirsch and Hettlich \cite{KiHe15}).\par
 
 The Green Identities and in particular the third Green Identity require  the values on the boundary of  the vector field and of the normal derivatives of its components, and the values  of the Laplace operator of the components of the vector field in the interior.
 
 The aim of the present paper is to 
  prove the Green formulas for vector valued  
 H\"older continuous vector fields,  which  may  not have a classical normal derivative at the boundary points of $\Omega$ and  that may have an infinite Dirichlet integral around the boundary of $\Omega$. 
 
 In order overcome the difficulty of a lack of classical normal derivative at the boundary points of $\Omega$ and of  summability properties of the gradient, we resort to
   the definition of normal derivative on the boundary of
   \cite{La23b}, \cite{La24b} that applies to $\alpha$-H\"{o}lder continuous functions with the additional
   property that the corresponding Laplace operator belongs to the Schauder class with negative exponent $C^{-1,\alpha}$ (cf.~Definition \ref{defn:sch-1}), to an extension operator for the class $C^{-1,\alpha}$
   and to results on layer and volume potential of \cite{La23c}, \cite{La25a}.  
   
\section{Preliminaries and notation}\label{sec:prelnot} Unless otherwise specified,  we assume  throughout the paper that
\[
n\in {\mathbb{N}}\setminus\{0,1\}\,,
\]
where ${\mathbb{N}}$ denotes the set of natural numbers including $0$. As customary in the literature of electromagnetism, we  set
\begin{eqnarray}\label{eq:scvepr}
 \lefteqn{a\cdot b\equiv \sum_{j=1}^na_jb_j\qquad\forall a\equiv (a_1,\dots,a_n), b\equiv (b_1,\dots,b_n)\in      {\mathbb{C}}^n\,,
 }
 \\ \nonumber
 \lefteqn{a\bar{\wedge} b\equiv 
 \left(a_2b_3-a_3b_2,a_3b_1-a_1b_3,a_1b_2-a_2b_1\right)
 }
 \\ \nonumber
&&\qquad\qquad\qquad\qquad\qquad\qquad 
  \qquad\forall a\equiv (a_1,a_2,a_3), b\equiv (b_1,b_2,b_3)\in      {\mathbb{C}}^3\,,
\end{eqnarray}
thus not only for real components.  For all $r\in]0,+\infty[$, $ x\in{\mathbb{R}}^{n}$, 
$x_{j}$ denotes the $j$-th coordinate of $x$, 
$| x|$ denotes the Euclidean modulus of $ x$ in
${\mathbb{R}}^{n}$, and ${\mathbb{B}}_{n}( x,r)$ denotes the ball $\{
y\in{\mathbb{R}}^{n}:\, | x- y|<R\}$. Let $\Omega$ be an open subset of ${\mathbb{R}}^n$. $C^{1}(\Omega)$ denotes the set of continuously differentiable functions from $\Omega$ to ${\mathbb{C}}$. 
 If $s\in {\mathbb{N}}\setminus\{0\}$, $f\in \left(C^{1}(\Omega)\right)^{s} $, then   $Df$ denotes the Jacobian matrix of $f$.   
 Instead, we denote the gradient of a function  by  $\nabla$. 
For us the gradient is always a column vector, which may have complex components.  
Let  $\eta\equiv
(\eta_{1},\dots ,\eta_{n})$ be in ${\mathbb{N}}^{n}$, $|\eta |\equiv
\eta_{1}+\dots +\eta_{n}  $. Then $D^{\eta} f$ denotes
$\frac{\partial^{|\beta|}f}{\partial
x_{1}^{\eta_{1}}\dots\partial x_{n}^{\eta_{n}}}$, and we also use standard abbreviations as $\partial_{x_l}\equiv \frac{\partial}{\partial x_l}$.\par

For the (classical) definition of   open Lipschitz subset of ${\mathbb{R}}^n$ and of   open subset of ${\mathbb{R}}^n$ 
   of class $C^{m}$ or of class $C^{m,\alpha}$
  and of the H\"{o}lder and Schauder spaces $C^{m,\alpha}(\overline{\Omega})$
  on the closure $\overline{\Omega}$ of  an open set $\Omega$ and 
  of the H\"{o}lder and Schauder spaces
   $C^{m,\alpha}(\partial\Omega)$ 
on the boundary $\partial\Omega$ of an open set $\Omega$ for some $m\in{\mathbb{N}}$, $\alpha\in ]0,1]$, we refer for example to
    Dalla Riva, the author and Musolino  \cite[\S 2.3, \S 2.6, \S 2.7, \S 2.9, \S 2.11, \S 2.13,   \S 2.20]{DaLaMu21}. 
Then $C^{m,\alpha}_{{\mathrm{loc}}}(\overline{\Omega }) $  denotes 
the space  of those functions $f\in C^{m}(\overline{\Omega} ) $ such that $f_{|\overline{\Omega'}} $ belongs to $
C^{m,\alpha}(   \overline{ \Omega' }   )$ for all bounded open subsets $\Omega'$ of ${\mathbb{R}}^n$ such that $\overline{\Omega'}\subseteq\overline{\Omega}$. 
The space of complex valued functions of class $C^m$ with compact support in an open set $\Omega$ of ${\mathbb{R}}^n$ is denoted $C^m_c(\Omega)$ and similarly for $C^\infty_c(\Omega)$. We also set ${\mathcal{D}}(\Omega)\equiv C^\infty_c(\Omega)$. Then the dual ${\mathcal{D}}'(\Omega)$ is known to be the space of distributions in $\Omega$. The support either of a function or of a distribution is denoted by the abbreviation `${\mathrm{supp}}$'.  We also set
\begin{equation}\label{eq:exto}
\Omega^-\equiv {\mathbb{R}}^n\setminus\overline{\Omega}\,,
\end{equation} 
for the exterior of $\Omega$. We denote by $\nu_\Omega$ or simply by $\nu$ the outward unit normal of $\Omega$ on $\partial\Omega$. Then $\nu_{\Omega^-}=-\nu_\Omega$ is the outward unit normal of $\Omega^-$ on $\partial\Omega=\partial\Omega^-$.

Morever, we retain the standard notation for the Lebesgue spaces $L^p$ for $p\in [1,+\infty]$ (cf.~\textit{e.g.}, Folland \cite[Chapter~6]{Fo99}, \cite[\S 2.1]{DaLaMu21}) and
$m_n$ denotes the
$n$ dimensional Lebesgue measure.  
\begin{definition} 
\label{defn:sch-1} 
 Let $\alpha\in]0,1]$. Let $\Omega$ be a bounded open subset of ${\mathbb{R}}^{n}$. We denote by $C^{-1,\alpha}(\overline{\Omega})$ the subspace 
 \[
 \left\{
 f_{0}+\sum_{j=1}^{n}\frac{\partial}{\partial x_{j}}f_{j}:\,f_{j}\in 
 C^{0,\alpha}(\overline{\Omega})\ \forall j\in\{0,\dots,n\}
 \right\}\,,
 \]
 of the space of distributions ${\mathcal{D}}'(\Omega)$  in $\Omega$ and we set
 \begin{eqnarray}
\label{defn:sch-2}
\lefteqn{
\|f\|_{  C^{-1,\alpha}(\overline{\Omega})  }
\equiv\inf\biggl\{\biggr.
\sum_{j=0}^{n}\|f_{j}\|_{ C^{0,\alpha}(\overline{\Omega})  }
:\,
}
\\ \nonumber
&&\qquad\qquad\qquad\quad
f=f_{0}+\sum_{j=1}^{n}\frac{\partial}{\partial x_{j}}f_{j}\,,\ 
f_{j}\in C^{0,\alpha}(\overline{\Omega})\ \forall j\in \{0,\dots,n\}
\biggl.\biggr\}\,.
\end{eqnarray}
\end{definition}
$(C^{-1,\alpha}(\overline{\Omega}), \|\cdot\|_{  C^{-1,\alpha}(\overline{\Omega})  })$ is known to be a Banach space and  is continuously embedded into ${\mathcal{D}}'(\Omega)$. Also, $C^{0,\alpha}(\overline{\Omega})$ is continuously embedded into $C^{-1,\alpha}(\overline{\Omega})$ and  the partial differentiation $\frac{\partial}{\partial x_{j}}$ is continuous from 
$C^{0,\alpha}(\overline{\Omega})$ to $C^{-1,\alpha}(\overline{\Omega})$ for all $j\in\{1,\dots,n\}$ (see Dalla Riva, the author and Musolino \cite[\S 2.22]{DaLaMu21}). Then we have the following statement of \cite[Prop.~3.1]{La24c} that shows that the elements of $C^{-1,\alpha}(\overline{\Omega}) $  can be extended to elements of the dual of $C^{1,\alpha}(\overline{\Omega})$.  Here we emphasize that   the elements of $C^{-1,\alpha}(\overline{\Omega}) $ belong   to the dual of ${\mathcal{D}}(\Omega)$ by definition.
\begin{proposition}\label{prop:nschext}
 Let $\alpha\in]0,1[$. Let $\Omega$ be a bounded open Lipschitz subset of ${\mathbb{R}}^{n}$.  There exists one and only one  linear and continuous extension operator $E^\sharp_\Omega $ from $C^{-1,\alpha}(\overline{\Omega})$ to $\left(C^{1,\alpha}(\overline{\Omega})\right)'$ such that
 \begin{eqnarray}\label{prop:nschext2}
\lefteqn{
\langle E^\sharp_\Omega[f],v\rangle 
}
\\ \nonumber
&&\ \
 =
\int_{\Omega}f_{0}v\,dx+\int_{\partial\Omega}\sum_{j=1}^{n} (\nu_{\Omega})_{j}f_{j}v\,d\sigma
 -\sum_{j=1}^{n}\int_{\Omega}f_{j}\frac{\partial v}{\partial x_j}\,dx
\quad \forall v\in C^{1,\alpha}(\overline{\Omega}) 
\end{eqnarray}
for all $f=  f_{0}+\sum_{j=1}^{n}\frac{\partial}{\partial x_{j}}f_{j}\in C^{-1,\alpha}(\overline{\Omega}) $. Moreover, 
\begin{equation}\label{prop:nschext1}
E^\sharp_\Omega[f]_{|\Omega}=f\,, \ i.e.,\ 
\langle E^\sharp_\Omega[f],v\rangle =\langle f,v\rangle \qquad\forall v\in {\mathcal{D}}(\Omega)
\end{equation}
for all $f\in C^{-1,\alpha}(\overline{\Omega})$ and
\begin{equation}\label{prop:nschext3}
\langle E^\sharp_\Omega[f],v\rangle =\langle f,v\rangle =\int_\Omega fv\,dx
\qquad\forall v\in C^{1,\alpha}(\overline{\Omega})
\end{equation}
for all $f\in C^{0,\alpha}(\overline{\Omega})$.
\end{proposition}
In case $f\equiv (f_1,\dots,f_n)\in C^{-1,\alpha}(\overline{\Omega}, {\mathbb{C}}^n)$, we set
\[
E^\sharp_\Omega[f]\equiv (E^\sharp_\Omega[f_1],\dots,E^\sharp_\Omega[f_n])\,.
\]
Next we introduce the following subspace of those $\alpha$-H\"{o}lder continuous functions for which we can define the normal derivative on the boundary.

\begin{definition}\label{defn:c0ade}
 Let   $\alpha\in ]0,1]$. Let $\Omega$ be a bounded open  subset of ${\mathbb{R}}^{n}$. Let
 \begin{eqnarray}\label{defn:c0ade1}
C^{0,\alpha}(\overline{\Omega})_\Delta
&\equiv&\biggl\{u\in C^{0,\alpha}(\overline{\Omega}):\,\Delta u\in C^{-1,\alpha}(\overline{\Omega})\biggr\}\,,
\\ \nonumber
\|u\|_{ C^{0,\alpha}(\overline{\Omega})_\Delta }
&\equiv& \|u\|_{ C^{0,\alpha}(\overline{\Omega})}
+\|\Delta u\|_{C^{-1,\alpha}(\overline{\Omega})}
\qquad\forall u\in C^{0,\alpha}(\overline{\Omega})_\Delta\,.
\end{eqnarray}
\end{definition}
Since $C^{0,\alpha}(\overline{\Omega})$ and $C^{-1,\alpha}(\overline{\Omega})$ are Banach spaces,   $\left(\|u\|_{ C^{0,\alpha}(\overline{\Omega})_\Delta }, \|\cdot \|_{ C^{0,\alpha}(\overline{\Omega})_\Delta }\right)$ is a Banach space. For subsets $\Omega$ that are not necessarily bounded, we introduce the following   statement of 
\cite[Lem.~2.5]{La25}.
\begin{lemma}\label{lem:c1alcof}
 Let   $\alpha\in ]0,1]	$. Let $\Omega$ be an open  subset of ${\mathbb{R}}^{n}$. Then the space
\begin{eqnarray}\label{lem:c1alcof1}
\lefteqn{
 C^{0,\alpha}_{	{\mathrm{loc}}	}(\overline{\Omega})_\Delta\equiv\biggl\{
 f\in C^{0}(\overline{\Omega}):\, f_{|\overline{\Omega'}}\in C^{0,\alpha}(\overline{\Omega'})_\Delta\ \text{for\ all\  } 
 }
\\ \nonumber
&&\qquad\qquad\qquad\qquad 
 \text{bounded\ open\ subsets}\ \Omega'\ \text{of}\ {\mathbb{R}}^n\ \text{such\ that} \  \overline{\Omega'}\subseteq\overline{\Omega}  \biggr\}\,,
\end{eqnarray}
 with the family of seminorms
\begin{eqnarray}\label{lem:c1alcof2}
\lefteqn{
{\mathcal{P}}_{C^{0,\alpha}_{	{\mathrm{loc}}	}(\overline{\Omega})_\Delta}\equiv
\biggl\{
\|\cdot\|_{C^{0,\alpha}(\overline{\Omega'})_\Delta}:\,  
}
\\ \nonumber
&& \qquad\qquad\qquad 
 \Omega'\ \text{is\ a\ bounded\ open  subset\ of\ }  {\mathbb{R}}^n \ \text{such\ that} \  \overline{\Omega'}\subseteq\overline{\Omega}
\biggr\}
\end{eqnarray}
is a Fr\'{e}chet space.
\end{lemma}
 Next we   introduce a subspace of  $C^{1,\alpha}(\overline{\Omega})$ that we need in the sequel as in \cite[Defn.~2.9]{La25}.  
\begin{definition}\label{defn:c1ade}
 Let   $\alpha\in ]0,1]		$. Let $\Omega$ be a bounded open  subset of ${\mathbb{R}}^{n}$. Let
 \begin{eqnarray}\label{defn:c1ade1}
C^{1,\alpha}(\overline{\Omega})_\Delta
&\equiv&\biggl\{u\in C^{1,\alpha}(\overline{\Omega}):\,\Delta u\in C^{0,\alpha}(\overline{\Omega})\biggr\}\,,
\\ \nonumber
\|u\|_{ C^{1,\alpha}(\overline{\Omega})_\Delta }
&\equiv& \|u\|_{ C^{1,\alpha}(\overline{\Omega})}
+\|\Delta u\|_{C^{0,\alpha}(\overline{\Omega})}
\qquad\forall u\in C^{1,\alpha}(\overline{\Omega})_\Delta\,.
\end{eqnarray}
\end{definition}
 If $\Omega$ is not necessarily bounded, then $C^{1,\alpha}_{	{\mathrm{loc}}	}(\overline{\Omega})_\Delta$ denotes the set of $f\in C^{0}(\overline{\Omega})$ such that $ f_{|\overline{\Omega'}}\in C^{1,\alpha}(\overline{\Omega'})_\Delta $ for all 
 bounded  open  subsets $\Omega'$ of ${\mathbb{R}}^n$ such that $\overline{\Omega'}\subseteq\overline{\Omega}$.
 
By \cite{La24c}, one can define a linear map $\partial_{\nu_{\Omega}}$ from 
$C^{0,\alpha}(\overline{\Omega})_\Delta$ to the dual space $\left(C^{1,\alpha}(\partial\Omega)\right)'$ that coincides with the classical $\partial_{\nu_{\Omega}}$-normal derivative on the subspace $C^{1,\alpha}(\overline{\Omega})$ of $C^{0,\alpha}(\overline{\Omega})_\Delta$ and the  image of $\partial_{\nu_{\Omega}}$ coincides with the  Banach space
$V^{-1,\alpha}(\partial\Omega)$ that has been introduced and characterized in \cite[Defn.~13.2, 15.10, Thm.~18.1]{La24b}. Moreover, we have the following statement  of \cite[Prop.~6.6]{La24c}  on the continuity of  $\partial_{\nu_{\Omega}}$ on $C^{0,\alpha}(\overline{\Omega})_\Delta$. 
\begin{proposition}\label{prop:ricodnu}
 Let   $\alpha\in ]0,1[$. Let $\Omega$ be a bounded open  subset of 
 ${\mathbb{R}}^{n}$ of class $C^{1,\alpha}$. Then the distributional normal derivative   $\partial_{\nu_\Omega}$ is a continuous surjection of $C^{0,\alpha}(\overline{\Omega})_\Delta$ onto $V^{-1,\alpha}(\partial\Omega)$ and there exists a linear and continuos map $Z$ from $  V^{-1,\alpha}(\partial\Omega)$ to $ C^{0,\alpha}(\overline{\Omega})_\Delta $ such that
 \begin{equation}\label{prop:ricodnu1}
\partial_\nu Z[g]=g\qquad\forall g\in V^{-1,\alpha}(\partial\Omega)\,,
\end{equation}
\textit{i.e.}, $Z$ is a right inverse of  $\partial_{\nu_\Omega}$.  
\end{proposition}
Similarly, as in    \cite[\S 3]{La25}, one can define a linear map $\partial_{\nu_{\Omega^-}}$ from 
$C^{0,\alpha}_{ {\mathrm{loc}} }(\overline{\Omega^-})_\Delta$ to the dual space $\left(C^{1,\alpha}(\partial\Omega)\right)'$ that coincides with the classical   $\partial_{\nu_{\Omega^-}}$-normal derivative on the subspace $C^{1,\alpha}_{ {\mathrm{loc}} }(\overline{\Omega^-})$ of $C^{0,\alpha}_{ {\mathrm{loc}} }(\overline{\Omega^-})_\Delta$ and the  image of $\partial_{\nu_{\Omega^-}}$ coincides with the  Banach space
$V^{-1,\alpha}(\partial\Omega)$. Moreover, we have the following statement  of \cite[Thm.~1.1]{La25}  on the continuity of $\partial_{\nu_{\Omega^-}}$ on $C^{0,\alpha}_{ {\mathrm{loc}} }(\overline{\Omega^-})_\Delta$. 
\begin{proposition}\label{prop:recodnu}
 Let   $\alpha\in ]0,1[$. Let $\Omega$ be a bounded open  subset of 
 ${\mathbb{R}}^{n}$ of class $C^{1,\alpha}$.  Then the distributional normal derivative   $\partial_{\nu_{\Omega^-}}$ is a continuous surjection of $C^{0,\alpha}_{
{\mathrm{loc}}	}(\overline{\Omega^-})_\Delta$ onto $V^{-1,\alpha}(\partial\Omega)$ and there exists a linear and continuous  operator   $Z_-$ from  $ V^{-1,\alpha}(\partial\Omega)$ to $C^{0,\alpha}_{
{\mathrm{loc}}	}(\overline{\Omega^-})_\Delta $ such that
 \begin{equation}\label{prop:recodnu1}
\partial_{\nu_{\Omega^-}} Z_-[g]=g\qquad\forall g\in V^{-1,\alpha}(\partial\Omega)\,,
\end{equation}
\textit{i.e.}, $Z_-$ is a right inverse of  the operator $\partial_{\nu_{\Omega^-}}$. (See Lemma \ref{lem:c1alcof} for the topology of $C^{0,\alpha}_{
{\mathrm{loc}}	}(\overline{\Omega^-})_\Delta $).	 
\end{proposition}
\section{Preliminaries on layer potentials}\label{sec:acsilah-1a}

Let  $\alpha\in]0,1]$. Let  $\Omega$ be a bounded open subset of ${\mathbb{R}}^{n}$ of class $C^{1,\alpha}$. Let  $r_{|\partial\Omega}$  be the restriction map  from ${\mathcal{D}}({\mathbb{R}}^n)$ to $C^{1,\alpha}(\partial\Omega)$. Then the transpose map $r_{|\partial\Omega}^t$ is linear and continuous from $(C^{1,\alpha}(\partial\Omega))'$ to ${\mathcal{D}}'({\mathbb{R}}^n)$. Let $\lambda\in {\mathbb{C}}$. If $S_{n,\lambda} $ is a fundamental solution 
of the operator $\Delta+\lambda$ and $\mu\in (C^{1,\alpha}(\partial\Omega))'$, then the  (distributional) single layer  potential relative to $S_{n,\lambda} $ and $\mu$ is the distribution
\[
v_\Omega[S_{n,\lambda} ,\mu]=(r_{|\partial\Omega}^t\mu)\ast S_{n,\lambda}  \in {\mathcal{D}}'({\mathbb{R}}^n) 
\]
 and we  set
\begin{eqnarray}\label{eq:dsila}
v_\Omega^+[S_{n,\lambda} ,\mu]&\equiv&\left((r_{|\partial\Omega}^t\mu)\ast S_{n,\lambda}  \right)_{|\Omega}
\qquad\text{in}\ \Omega\,,
\\ \nonumber
v_\Omega^-[S_{n,\lambda} ,\mu] &\equiv&
\left((r_{|\partial\Omega}^t\mu)\ast S_{n,\lambda}  \right)_{|\Omega^-}
\qquad\text{in}\ \Omega^-\,.
\end{eqnarray}
It is also known that the restriction of $v_\Omega[S_{n,\lambda} ,\mu]$ to ${\mathbb{R}}^n\setminus\partial\Omega$ equals the (distribution that is associated to) the function
\[
 \langle (r_{|\partial\Omega}^t\mu)(y),S_{n,\lambda} (\cdot-y)\rangle \,.
\]
In the cases in which both $v_\Omega^+[S_{n,\lambda} ,\mu]$ and $v_\Omega^-[S_{n,\lambda} ,\mu]$ admit a continuous extension to $\overline{\Omega}$ and to $\overline{\Omega^-}$, respectively, we still use the symbols $v_\Omega^+[S_{n,\lambda} ,\mu]$ and $v_\Omega^-[S_{n,\lambda} ,\mu]$ for the continuous extensions and if the values of $v_\Omega^\pm[S_{n,\lambda} ,\mu](x)$ coincide for each $x\in\partial\Omega$, then we set
\[
V_\Omega[S_{n,\lambda} ,\mu](x)\equiv v_\Omega^+[S_{n,\lambda} ,\mu](x)=v_\Omega^-[S_{n,\lambda} ,\mu]^-(x)\qquad\forall x\in\partial\Omega\,.
\]
If $\mu$ is continuous, then it is known that $v_\Omega[S_{n,\lambda} ,\mu ]$ is continuous in ${\mathbb{R}}^n$ (cf.~\textit{e.g.}, \cite[Lem.~4.2 (i), Lem.~6.2]{DoLa17}).   For the classical  properties of the acoustic single layer potential, we refer for example to  the paper \cite{DoLa17} of the author and Dondi and to \cite[\S 5]{La25a} if $\mu\in V^{-1,\alpha}(\partial\Omega)$. If $\lambda=0$, \textit{i.e.} if $\Delta+\lambda $ is the Laplace operator, then we usually  consider the fundamental solution $S_n$ of $\Delta$ that is delivered by the formula
 \[
S_{n}(\xi)\equiv
\left\{
\begin{array}{lll}
\frac{1}{s_{n}}\ln  |\xi| \qquad &   \forall \xi\in 
{\mathbb{R}}^{n}\setminus\{0\},\quad & {\mathrm{if}}\ n=2\,,
\\
\frac{1}{(2-n)s_{n}}|\xi|^{2-n}\qquad &   \forall \xi\in 
{\mathbb{R}}^{n}\setminus\{0\},\quad & {\mathrm{if}}\ n>2\,,
\end{array}
\right.
\]
where $s_{n}$ denotes the $(n-1)$ dimensional measure of 
$\partial{\mathbb{B}}_{n}(0,1)$.  Next we introduce the following (classical) technical statement on the  double layer potential (cf.~\textit{e.g.}, \cite[Thm.~5.1]{La25a}).
\begin{theorem}\label{thm:dlay}
 Let  $\alpha\in]0,1[$. Let $\Omega$ be a bounded open subset of  ${\mathbb{R}}^n$ of class $C^{1,\alpha}$. Let $\lambda\in {\mathbb{C}}$.  Let $S_{n,\lambda} $ be a fundamental solution 
of the operator $\Delta+\lambda$. If $\mu\in C^{0,\alpha}(\partial\Omega)$, and
\begin{equation}\label{thm:dlay1}
w_\Omega[S_{n,\lambda} ,\mu](x)\equiv\int_{\partial\Omega}\frac{\partial}{\partial\nu_{\Omega,y}}\left(S_{n,\lambda} (x-y)\right)\mu(y)\,d\sigma_y\qquad\forall x\in {\mathbb{R}}^n\,,
\end{equation}
where
\[
\frac{\partial}{\partial \nu_{\Omega,y} }
\left(S_{n,\lambda}(x-y)\right)\equiv
  -DS_{n,\lambda}(x-y) \nu_{\Omega}(y) \qquad\forall (x,y)\in\mathbb{R}^n\times\partial\Omega\,, x\neq y\,,
 \]
then the restriction 
$w_\Omega[S_{n,\lambda} ,\mu]_{|\Omega}$ can be extended uniquely to a function  
$w^{+}_\Omega [S_{n,\lambda} ,\mu]$ of class $ C^{0,\alpha}(\overline{\Omega})$ and $w_\Omega[S_{n,\lambda} ,\mu]_{|{\mathbb{R}}^n\setminus\overline{\Omega}}$ can be extended uniquely to a function  
$w^{-}_\Omega [S_{n,\lambda} ,\mu]$ of class  $
C^{0,\alpha}_{ {\mathrm{loc}} }(\overline{\Omega^{-}})$. Moreover, we have the following jump relation
\begin{equation}\label{thm:dlay1a}
w^{\pm}_\Omega [S_{n,\lambda},\mu](x)
=\pm\frac{1}{2}\mu(x)+w_\Omega[S_{n,\lambda},\mu](x)
\qquad\forall x\in\partial\Omega\,.
\end{equation}
 \end{theorem}
For the classical  properties of the acoustic double layer potential, we refer for example to  the paper \cite[\S 7]{DoLa17} of the author and Dondi and to \cite[\S 5]{La25a}. We also set
\begin{equation}\label{thm:dlaybdry}
W_\Omega[S_{n,\lambda} ,\mu](x)\equiv w_\Omega[S_{n,\lambda} ,\mu](x)\qquad\forall x\in\partial\Omega\,.
\end{equation}
Next we consider the volume potential. Let $\alpha\in]0,1]$ and $m\in {\mathbb{N}}$.  If $\Omega$ is a  bounded open subset of ${\mathbb{R}}^{n}$, then we can consider the restriction map $r_{|\overline{\Omega}}$ from ${\mathcal{D}}({\mathbb{R}}^n)$ to $C^{m,\alpha}(\overline{\Omega})$. Then the transpose map $r_{|\overline{\Omega}}^t$ is linear and continuous from $(C^{m,\alpha}(\overline{\Omega}))'$ to ${\mathcal{D}}'({\mathbb{R}}^n)$. Moreover, if $\mu\in (C^{m,\alpha}(\overline{\Omega}))'$, then $r_{|\overline{\Omega}}^t\mu$ has compact support. Hence, it makes sense to consider the convolution of 
  $r_{|\overline{\Omega}}^t\mu$ with  the fundamental solution of either the Laplace or the Helmholtz  operator. Thus we are now ready to introduce the following known definition.
 \begin{definition}\label{defn:dvpsl}
 Let $\alpha\in]0,1]$, $m\in {\mathbb{N}}$. 
 Let   $\Omega$ be a bounded open subset of ${\mathbb{R}}^{n}$. Let $\lambda\in {\mathbb{C}}$.  Let $S_{n,\lambda} $ be a fundamental solution 
of the operator $\Delta+\lambda$. If $\mu\in (C^{m,\alpha}(\overline{\Omega}))'$, then the (distributional) volume potential relative to $S_{n,\lambda} $ and $\mu$ is the distribution
\[
{\mathcal{P}}_\Omega[S_{n,\lambda} ,\mu]=(r_{|\overline{\Omega}}^t\mu)\ast S_{n,\lambda}  \in {\mathcal{D}}'({\mathbb{R}}^n)\,.
\]
\end{definition}
Under the assumptions of Definition \ref{defn:dvpsl}, we  set
\begin{eqnarray}\label{prop:dvpsl3}
{\mathcal{P}}_\Omega^+[S_{n,\lambda} ,\mu]&\equiv&\left((r_{|\overline{\Omega}}^t\mu)\ast S_{n,\lambda}  \right)_{|\Omega}
\qquad\text{in}\ \Omega\,,
\\ \nonumber
{\mathcal{P}}_\Omega^-[S_{n,\lambda} ,\mu]  &\equiv&
\left((r_{|\overline{\Omega}}^t\mu)\ast S_{n,\lambda}  \right)_{|\Omega^-}
\qquad\text{in}\ \Omega^-\,.
\end{eqnarray}

\section{Preliminary distributional forms of the first and second  Green Identities 
 for vector valued H\"{o}lder continuous functions}\label{sec:difisegrid}

\begin{theorem}[of the first vector Green Identity]\label{thm:fivegriddis}
 Let $\Omega$ be a bounded open Lipschitz subset of ${\mathbb{R}}^3$. Let
 \[
 a\in C^{0,\alpha}(\overline{\Omega},{\mathbb{C}}^3) \,, \ \
 b\in {\mathcal{D}}'( \Omega,{\mathbb{C}}^3)\,,\ \
{\mathrm{curl}}\,b \in C^{1,\alpha}(\overline{\Omega},{\mathbb{C}}^3)\,,\ \ 
{\mathrm{div}}\,b \in C^{1,\alpha}(\overline{\Omega},{\mathbb{C}})\,.
 \]
Then $\Delta b\in C^{0,\alpha}(\overline{\Omega},{\mathbb{C}}^3)$ and
\begin{eqnarray}\label{thm:fivegriddis1}
\lefteqn{
\int_\Omega a \cdot \Delta b\,dx+ 
\langle E^\sharp_\Omega[{\mathrm{curl}}\,a],{\mathrm{curl}}\,b\rangle
}
\\ \nonumber
&&\qquad
+\langle E^\sharp_\Omega[{\mathrm{div}}\,a],{\mathrm{div}}\,b\rangle
=\int_{\partial\Omega}(\nu_\Omega\cdot a){\mathrm{div}}\,b
+(\nu_\Omega\bar{\wedge} a)\cdot {\mathrm{curl}}\,b
\,d\sigma\,.
 \end{eqnarray}
\end{theorem}
{\bf Proof.} By our assumptions on $b$, we have
\[
\Delta b=D{\mathrm{div}}\,b-{\mathrm{curl}}\,{\mathrm{curl}}\,b\in C^{0,\alpha}(\overline{\Omega},{\mathbb{C}}^3)\,.
\]
Then by applying \cite[Thm.~2.14 (ii)]{La26b}  to $A=a$, $v={\mathrm{curl}}\,b$, we obtain
\begin{eqnarray*} 
\lefteqn{
\langle E^\sharp_\Omega[{\mathrm{curl}}\,A], {\mathrm{curl}}\,b\rangle
=\int_\Omega A\cdot  {\mathrm{curl}}\,  {\mathrm{curl}}\,b\,dx+\int_{\partial\Omega}(\nu_\Omega\bar{\wedge}A)\cdot {\mathrm{curl}}\,b\,d\sigma
}
\\ \nonumber
&&\qquad 
=-\int_\Omega A\cdot\Delta b\,dx+\int_\Omega A\cdot D{\mathrm{div}}\,b\,dx
+\int_{\partial\Omega}(\nu_\Omega\bar{\wedge}A)\cdot {\mathrm{curl}}\,b\,d\sigma\,.
\end{eqnarray*}
Then  \cite[Prop.~2.11]{La26b}  with $A=a$, $v={\mathrm{div}}\,b$ implies that
\[
\langle E^\sharp_\Omega[{\mathrm{div}}\, A],{\mathrm{div}}\,b\rangle 
+\int_\Omega A\cdot D{\mathrm{div}}\,b\,dx=\int_{\partial\Omega}\nu_\Omega\cdot A\, {\mathrm{div}}\,b\,d\sigma\,.
\]
Hence,
\begin{eqnarray*} 
\lefteqn{
\langle E^\sharp_\Omega[{\mathrm{curl}}\,A], {\mathrm{curl}}\,b\rangle
=-\int_\Omega A\cdot\Delta b\,dx
}
\\ \nonumber
&&\qquad 
-
\langle E^\sharp_\Omega[{\mathrm{div}}\, A],{\mathrm{div}}\,b\rangle
+\int_{\partial\Omega}\nu_\Omega\cdot A\, {\mathrm{div}}\,b\,d\sigma
+\int_{\partial\Omega}(\nu_\Omega\bar{\wedge}A)\cdot {\mathrm{curl}}\,b\,d\sigma
\end{eqnarray*}
and thus the proof is complete.\hfill  $\Box$ 

\vspace{\baselineskip}

As an immediate corollary, we have the following statement (see also equality (\ref{prop:nschext3}) for the functions $\Delta a$ and $\Delta b$.).
\begin{theorem}[of the second vector Green Identity]\label{thm:sevegriddis0a}
 Let $\Omega$ be a bound\-ed open Lipschitz subset of ${\mathbb{R}}^3$. 
 Let 
 \[
a,b\in C^{0,\alpha}(\overline{\Omega},{\mathbb{C}}^3) \,,\quad {\mathrm{curl}}\,a, 
{\mathrm{curl}}\,b \in C^{1,\alpha}(\overline{\Omega},{\mathbb{C}}^3)\,,\quad {\mathrm{div}}\,a, 
{\mathrm{div}}\,b \in C^{1,\alpha}(\overline{\Omega},{\mathbb{C}})\,.
\]
Then $\Delta a$, $\Delta b\in C^{0,\alpha}(\overline{\Omega},{\mathbb{C}}^3)$ and
 \begin{eqnarray}\label{thm:sevegriddis0a1}
\lefteqn{
\int_\Omega b\cdot \Delta a\,dx
-
\int_\Omega a\cdot\Delta b\,dx
=
\int_{\partial\Omega}(\nu_\Omega\cdot b){\mathrm{div}}\,a
+(\nu_\Omega\bar{\wedge} b)\cdot{\mathrm{curl}}\,a
\,d\sigma
}
\\ \nonumber
&&\qquad\qquad\qquad\qquad\qquad\qquad
-
\int_{\partial\Omega}(\nu_\Omega\cdot a){\mathrm{div}}\,b
+(\nu_\Omega\bar{\wedge} a)\cdot{\mathrm{curl}}\,b
\,d\sigma
\\ \nonumber
&& 
=\int_{\partial\Omega}
\left[
\nu_\Omega {\mathrm{div}}\,a
+ ({\mathrm{curl}}\,a) \bar{\wedge}\nu_\Omega
\right]\cdot b
\,d\sigma
-
\int_{\partial\Omega}
\left[
\nu_\Omega{\mathrm{div}}\,b
+ ({\mathrm{curl}}\,b)\bar{\wedge}\nu_\Omega
\right]\cdot a\,d\sigma
 \,.
 \end{eqnarray}
  \end{theorem}
Here the  second equality of (\ref{thm:sevegriddis0a1}) follows by elementary algebraic properties of
the scalar and of the vector product. By a different choice of the regularity conditions on $a$ and $b$ one can prove this second form of the second vector Green Identity, which differs from the classical for we make no integrability assunptions on the Laplace operator of the involved functions.
\begin{theorem}[of the second vector Green Identity]\label{thm:sevegriddis}
 Let $\Omega$ be a bound\-ed open Lipschitz subset of ${\mathbb{R}}^3$. 
 Let $a,b\in C^{1,\alpha}(\overline{\Omega},{\mathbb{C}}^3)$. Then
 \begin{eqnarray}\label{thm:sevegriddis1}
\lefteqn{
\langle E^\sharp_\Omega[\Delta a],b\rangle
-
\langle E^\sharp_\Omega[\Delta b],a\rangle
=
\int_{\partial\Omega}(\nu_\Omega\cdot b){\mathrm{div}}\,a
+(\nu_\Omega\bar{\wedge} b)\cdot{\mathrm{curl}}\,a
\,d\sigma
}
\\ \nonumber
&&\qquad\qquad\qquad\qquad\qquad\qquad
-
\int_{\partial\Omega}(\nu_\Omega\cdot a){\mathrm{div}}\,b
+(\nu_\Omega\bar{\wedge} a)\cdot{\mathrm{curl}}\,b
\,d\sigma
\\ \nonumber
&& 
=\int_{\partial\Omega}
\left[
\nu_\Omega {\mathrm{div}}\,a
+ ({\mathrm{curl}}\,a) \bar{\wedge}\nu_\Omega
\right]\cdot b
\,d\sigma
-
\int_{\partial\Omega}
\left[
\nu_\Omega{\mathrm{div}}\,b
+ ({\mathrm{curl}}\,b)\bar{\wedge}\nu_\Omega
\right]\cdot a\,d\sigma
 \,.
 \end{eqnarray}
  \end{theorem}
{\bf Proof.} Let $\beta\in]0,\alpha[$. By  \cite[Lem.~A.3]{La24c},   there exist  sequences $\{a_j\}_{j\in {\mathbb{N}}}$, $\{b_j\}_{j\in {\mathbb{N}}}$  in 
 $C^{\infty}(\overline{\Omega}, {\mathbb{C}}^3)$ such that
\[
 \lim_{j\to\infty}a_j=a\,, \quad\lim_{j\to\infty}b_j=b\quad\text{in}\ C^{1,\beta}(\overline{\Omega})\,.
\]
Then the second vector Green Identity of Theorem \ref{thm:sevegriddis0a}, 
equality (\ref{prop:nschext3}) for the functions $\Delta a_j$ and $\Delta b_j$, the continuity of $\Delta$ from $C^{1,\beta}(\overline{\Omega})$ to $C^{-1,\beta}(\overline{\Omega})$ and of the operator $E^\sharp_\Omega$ 
of Proposition \ref{prop:nschext} from $C^{-1,\beta}(\overline{\Omega})$
to $\left(C^{1,\beta}(\overline{\Omega})\right)'$ and the continuity of the
canonical duality pairing 
$
\langle\cdot,\cdot\rangle
$
on
\[
\left(C^{1,\beta}(\overline{\Omega})\right)'\times  C^{1,\beta}(\overline{\Omega})
\]
 imply that
\begin{eqnarray*} 
\lefteqn{\int_{\partial\Omega}(\nu_\Omega\cdot b){\mathrm{div}}\,a
+(\nu_\Omega\bar{\wedge} b)\cdot{\mathrm{curl}}\,a
\,d\sigma
- \int_{\partial\Omega}(\nu_\Omega\cdot a){\mathrm{div}}\,b
+(\nu_\Omega\bar{\wedge} a)\cdot{\mathrm{curl}}\,b
\,d\sigma
}
\\ \nonumber
\lefteqn{=\lim_{j\to\infty} 
 \int_{\partial\Omega}(\nu_\Omega\cdot b_j){\mathrm{div}}\,a_j
+(\nu_\Omega\bar{\wedge} b_j)\cdot{\mathrm{curl}}\,a_j
\,d\sigma
}
\\ \nonumber
&&\qquad\qquad\qquad 
- \int_{\partial\Omega}(\nu_\Omega\cdot a_j){\mathrm{div}}\,b_j
+(\nu_\Omega\bar{\wedge} a_j)\cdot{\mathrm{curl}}\,b_j
\,d\sigma
\\ \nonumber
&&\qquad
=\lim_{j\to\infty} \int_\Omega b_j\Delta a_j\,dx-
\int_\Omega a_j\Delta b_j
\,dx
\\ \nonumber
&&\qquad 
=\lim_{j\to\infty} \langle E^\sharp_\Omega[\Delta a_j],b_j\rangle
-
\langle 
E^\sharp_\Omega[\Delta b_j],a_j\rangle
= 
\langle E^\sharp_\Omega[\Delta a],b\rangle
-
\langle E^\sharp_\Omega[\Delta b],a\rangle
\,,
\end{eqnarray*}
and thus the proof of the first equality in (\ref{thm:sevegriddis1}) is complete. The second equality of (\ref{thm:sevegriddis1}) follows by elementary algebraic properties of
the scalar and of the vector product.\hfill  $\Box$ 

\vspace{\baselineskip}

\section{A distributional form for a boundary operator}\label{sec:bdryop}

If $\Omega$ is an open subset of ${\mathbb{R}}^n$ of class $C^1$ and  $j,l\in\{1,\dots,n\}$,  then $M_{jl}$ denotes the tangential derivative 
 operator from $C^{1}(\partial\Omega)$ to $C^0(\partial\Omega)$ that takes $f$ to  
 \begin{equation}
\label{mlr}
M_{jl}[f]\equiv (\nu_\Omega)_{j}\frac{\partial\tilde{f}}{\partial x_{l}}-
(\nu_\Omega)_{l}\frac{\partial\tilde{f}}{\partial x_{j}}\qquad {\text{on}}\ \partial\Omega\,,
\end{equation}
where  $\tilde{f}$ is any   extension of class $C^1$ of $f$  to an open neighborhood of $\partial\Omega$. We note that $M_{jl}[f]$ is independent of the specific choice of $\tilde{f}$ (cf.~\textit{e.g.}, Dalla Riva, the author and Musolino
 \cite[\S 2.21]{DaLaMu21}). Then the tangential gradient of $f$ is delivered by the fomula
 \begin{eqnarray}\label{defn:tangrad} 
\lefteqn{
{\mathrm{grad}}_{\partial\Omega}f(x)=\nabla\tilde{f}(x)-\left(\nabla\tilde{f}(x)\cdot\nu_\Omega(x)\right)\nu_\Omega(x)
}
\\ \nonumber
&&\qquad 
=\sum_{l,r=1}^n M_{lr}[f](x)(\nu_\Omega)_l(x)e_r
\qquad\forall x\in\partial\Omega\,,\  \forall f\in C^1(\partial\Omega  )	\,,
\end{eqnarray}
where  $\{e_1,\cdots,e_n\}$ is the canonical basis of ${\mathbb{R}}^n$ (cf.~Kirsch and Hettlich \cite[A.5]{KiHe15},  reference \cite[\S 2.21]{DaLaMu21} of Dalla Riva, the author and Musolino).  Then, we have 
 \begin{eqnarray}\label{lem:gagre1}
 \nu_\Omega\bar{\wedge} {\mathrm{grad}}_{\partial\Omega}\phi=M_{23}[\phi]e_1
-M_{13}[\phi] e_2+M_{12}[\phi] e_3\qquad   \text{on}\ \partial\Omega\,,
\\ \label{lem:gagre2}
\int_{\partial\Omega}M_{lr}[\varphi]\psi\,d\sigma=-
\int_{\partial\Omega}\varphi M_{lr}[\psi] \,d\sigma
\qquad\forall l,r\in \{1,\dots,n\}\,,
\end{eqnarray}
for all $\varphi$, $\psi\in C^{1}(\partial\Omega)$ (cf. \textit{e.g.}, \cite[Lem.~5.4]{La26b}, reference
\cite[Lem.~2.86]{DaLaMu21}  of Dalla Riva, the author and Musolino).
 Then we  have the following known definition.
 \begin{definition}\label{defn:tanderdis}
  Let $\alpha\in]0,1]$. Let $\Omega$ be a bounded open   subset of ${\mathbb{R}}^{n}$ of class $C^{1,\alpha}$.  If $\tau\in (C^{0,\alpha}(\partial\Omega))'$, then we set
\begin{equation}\label{defn:tanderdis1}
\langle M_{lr}[\tau],\varphi \rangle \equiv-\langle \tau,M_{lr}[\varphi]\rangle \qquad\forall \varphi\in C^{1,\alpha}(\partial\Omega)\,.
\end{equation}
for all $l,r\in \{1,\dots,n\}$.
\end{definition}
Then one can prove that $M_{lr}$ is linear and continuous from $C^{0,\alpha}(\partial\Omega)$
  to  $V^{-1,\alpha}(\partial\Omega)$ for all $l,r\in \{1,\dots,n\}$ (cf.~\cite[Prop.~5.13]{La26b}).
Next we would like to replace the argument of the boundary integrals in the right hand side of the second Green Identity in (\ref{thm:sevegriddis1}) by functions that depend   either only on normal derivatives of components of $a$ and $b$  or only on tangential derivatives of components of $a$ and $b$. Thus we introduce the following elementary lemma.
\begin{lemma}\label{lem:divcurlid}
 Let $\Omega$ be a bounded open  subset of ${\mathbb{R}}^{3}$ of class $C^1$. Let $b\in C^1(\overline{\Omega},{\mathbb{C}}^3)$. Then 
 \begin{equation}\label{lem:divcurlid1}
\nu_\Omega{\mathrm{div}}\,b
+ ({\mathrm{curl}}\,b)\bar{\wedge}\nu_\Omega
=\frac{\partial b}{\partial\nu_\Omega}
+\left(
\begin{array}{c}
 M_{12}[b_2]+M_{13}[b_3]
 \\
  -M_{12}[b_1]+M_{23}[b_3]
 \\
 - M_{13}[b_1]-M_{23}[b_2]
\end{array}
\right)\qquad\text{on}\ \partial\Omega\,.
\end{equation}
\end{lemma}
{\bf Proof.} By the definition of vector product and of the tangential derivatives, we have
\begin{eqnarray*} 
\lefteqn{
 (\nu_\Omega)_1{\mathrm{div}}\,b + e_1\cdot ({\mathrm{curl}}\,b)\bar{\wedge}\nu_\Omega
}
\\ \nonumber
&&\qquad 
=
 (\nu_\Omega)_1{\mathrm{div}}\,b +e_2\cdot ({\mathrm{curl}}\,b) (\nu_\Omega)_3
-e_3\cdot ({\mathrm{curl}}\,b) (\nu_\Omega)_2
\\ \nonumber
&&\qquad 
=
 (\nu_\Omega)_1{\mathrm{div}}\,b 
 -\left(\frac{\partial b_3}{\partial x_1}
 -\frac{\partial b_1}{\partial x_3}\right) (\nu_\Omega)_3
-\left(\frac{\partial b_2}{\partial x_1}
 -\frac{\partial b_1}{\partial x_2}\right) (\nu_\Omega)_2
 \\ \nonumber
&&\qquad 
= \frac{\partial b_1}{\partial x_1}(\nu_\Omega)_1+\frac{\partial b_2}{\partial x_2}(\nu_\Omega)_1
+\frac{\partial b_3}{\partial x_3}(\nu_\Omega)_1
-\frac{\partial b_3}{\partial x_1}(\nu_\Omega)_3
+\frac{\partial b_1}{\partial x_3}(\nu_\Omega)_3
\\ \nonumber
&&\qquad\quad 
- \frac{\partial b_2}{\partial x_1}(\nu_\Omega)_2
+\frac{\partial b_1}{\partial x_2}  (\nu_\Omega)_2
\\ \nonumber
&&\qquad 
= \frac{\partial b_1}{\partial \nu_\Omega}
+\frac{\partial b_2}{\partial x_2}(\nu_\Omega)_1- \frac{\partial b_2}{\partial x_1}(\nu_\Omega)_2
+\frac{\partial b_3}{\partial x_3}(\nu_\Omega)_1-\frac{\partial b_3}{\partial x_1}(\nu_\Omega)_3\,.
 \end{eqnarray*}
Similarly, 
\begin{eqnarray*} 
\lefteqn{
 (\nu_\Omega)_2{\mathrm{div}}\,b + e_2\cdot ({\mathrm{curl}}\,b)\bar{\wedge}\nu_\Omega
}
\\ \nonumber
&&\qquad 
= \frac{\partial b_2}{\partial \nu_\Omega}
-\frac{\partial b_1}{\partial x_2}(\nu_\Omega)_1+ \frac{\partial b_1}{\partial x_1}(\nu_\Omega)_2
+\frac{\partial b_3}{\partial x_3}(\nu_\Omega)_2-\frac{\partial b_3}{\partial x_2}(\nu_\Omega)_3\,,
 \\ \nonumber
\lefteqn{
 (\nu_\Omega)_3{\mathrm{div}}\,b + e_3\cdot ({\mathrm{curl}}\,b)\bar{\wedge}\nu_\Omega
}
\\ \nonumber
&&\qquad 
= \frac{\partial b_3}{\partial \nu_\Omega}
-\frac{\partial b_1}{\partial x_3}(\nu_\Omega)_1+ \frac{\partial b_1}{\partial x_1}(\nu_\Omega)_3
-\frac{\partial b_2}{\partial x_3}(\nu_\Omega)_2+\frac{\partial b_2}{\partial x_2}(\nu_\Omega)_3\,.
 \end{eqnarray*}\hfill  $\Box$ 

\vspace{\baselineskip}

We note that equality (\ref{lem:divcurlid1}) says that the differential operator
$\nu{\mathrm{div}}\,b
+ ({\mathrm{curl}}\,b)\bar{\wedge}\nu_\Omega$ can be decomposed as a sum of a
normal derivative and  of a tangential differential operator. We also point out the validity of the identities of the following lemma.
\begin{lemma}\label{lem:comtc1fu}
 Let $\Omega$ be a bounded open  subset of ${\mathbb{R}}^{3}$ of class $C^1$.   Let $a\in C^{1}(\partial \Omega,{\mathbb{C}}^3)$. Then the following statements hold.
 \begin{enumerate}
\item[(i)] If $b\in C^{1}(\partial \Omega,{\mathbb{C}}^3)$, then
\[
\int_{\partial\Omega}
\left(
\begin{array}{c}
 M_{12}[a_2]+M_{13}[a_3]
 \\
  -M_{12}[a_1]+M_{23}[a_3]
 \\
 - M_{13}[a_1]-M_{23}[a_2]
\end{array}
\right)\cdot b
\,d\sigma
=
\int_{\partial\Omega}
a\cdot \left(
\begin{array}{c}
 M_{12}[b_2]+M_{13}[b_3]
 \\
  -M_{12}[b_1]+M_{23}[b_3]
 \\
 - M_{13}[b_1]-M_{23}[b_2]
\end{array}
\right)   d\sigma\,.
\]
\item[(ii)] If $\phi\in C^{1}(\partial \Omega,{\mathbb{C}})$, then
\[
\int_{\partial\Omega}
\left(
\begin{array}{c}
 M_{12}[a_2]+M_{13}[a_3]
 \\
  -M_{12}[a_1]+M_{23}[a_3]
 \\
 - M_{13}[a_1]-M_{23}[a_2]
\end{array}
\right)\phi\,d\sigma
+\int_{\partial\Omega}
a\bar{\wedge} (\nu_\Omega \bar{\wedge} {\mathrm{grad}}_{\partial\Omega}\phi)\,d\sigma=0\,.
\]
\end{enumerate}
\end{lemma}
{\bf Proof.} (i) By equality (\ref{lem:gagre2}) on the tangential derivatives, we have
\begin{eqnarray*} 
\lefteqn{
\int_{\partial\Omega}
\left(
\begin{array}{c}
 M_{12}[a_2]+M_{13}[a_3]
 \\
  -M_{12}[a_1]+M_{23}[a_3]
 \\
 - M_{13}[a_1]-M_{23}[a_2]
\end{array}
\right)\cdot b
\,d\sigma
}
\\ \nonumber
&&  
=\int_{\partial\Omega}
(M_{12}[a_2]+M_{13}[a_3])b_1
+(-M_{12}[a_1]+M_{23}[a_3])b_2
\\ \nonumber
&&\quad
+(- M_{13}[a_1]-M_{23}[a_2])b_3\,d\sigma
\\ \nonumber
&& 
=-\int_{\partial\Omega}
a_2M_{12}[b_1]+a_3M_{13}[b_1]
-a_1M_{12}[b_2]+a_3M_{23}[b_2]
 \\ \nonumber
&&\quad
-a_1M_{13}[b_3]-a_2M_{23}[b_3]\,d\sigma
\\ \nonumber
&& 
= \int_{\partial\Omega}
(M_{12}[b_2]+M_{13}[b_3])a_1
+(-M_{12}[b_1]+M_{23}[b_3])a_2
 \\ \nonumber
&&\quad
+(- M_{13}[b_1]-M_{23}[b_2]) a_3\,d\sigma
=\int_{\partial\Omega}
a\cdot \left(
\begin{array}{c}
 M_{12}[b_2]+M_{13}[b_3]
 \\
  -M_{12}[b_1]+M_{23}[b_3]
 \\
 - M_{13}[b_1]-M_{23}[b_2]
\end{array}
\right) d\sigma
\,.
\end{eqnarray*}
(ii) By equalities (\ref{lem:gagre1}), (\ref{lem:gagre2}) on the tangential derivatives,  we have
\begin{eqnarray*} 
\lefteqn{
\int_{\partial\Omega}
\left(
\begin{array}{c}
 M_{12}[a_2]+M_{13}[a_3]
 \\
  -M_{12}[a_1]+M_{23}[a_3]
 \\
 - M_{13}[a_1]-M_{23}[a_2]
\end{array}
\right)\phi
\,d\sigma
=-\int_{\partial\Omega}
\left(
\begin{array}{c}
a_2M_{12}[\phi]+a_3M_{13}[\phi]
\\
-a_1M_{12}[\phi]+a_3M_{23}[\phi]
\\
-a_1M_{13}[\phi]-a_2M_{23}[\phi]
\end{array}
\right)
\,d\sigma
}
\\ \nonumber
&&\qquad\qquad\qquad  
=-\int_{\partial\Omega}
\left(
\begin{array}{c}
a_2(\nu_\Omega\bar{\wedge}{\mathrm{grad}}_{\partial\Omega} \phi)_3-a_3(\nu_\Omega\bar{\wedge}{\mathrm{grad}}_{\partial\Omega} \phi)_2
\\
-a_1(\nu_\Omega\bar{\wedge}{\mathrm{grad}}_{\partial\Omega} \phi)_3+a_3(\nu_\Omega\bar{\wedge}{\mathrm{grad}}_{\partial\Omega} \phi)_1
\\
a_1(\nu_\Omega\bar{\wedge}{\mathrm{grad}}_{\partial\Omega} \phi)_2-a_2(\nu_\Omega\bar{\wedge}{\mathrm{grad}}_{\partial\Omega} \phi)_1
\end{array}
\right)
\,d\sigma
\\ \nonumber
&&\qquad\qquad\qquad  
=-\int_{\partial\Omega} a\bar{\wedge} (\nu_\Omega\bar{\wedge}{\mathrm{grad}}_{\partial\Omega}\phi)\,d\sigma\,,
\end{eqnarray*}
and thus the proof is complete.\hfill  $\Box$ 

\vspace{\baselineskip}

 Then we find convenient to introduce the following definition.
\begin{definition}\label{defn:tanopt}
  Let $\alpha\in]0,1]$.  Let $\Omega$ be a bounded open  subset of ${\mathbb{R}}^{3}$ of class $C^{1,\alpha}$.   If $\tau\in (C^{0,\alpha}(\partial\Omega))'$, then we set
\begin{equation}\label{defn:tanopt1}
b_{\Omega,tang}[\tau]\equiv
\left(
 M_{12}[\tau_2]+M_{13}[\tau_3]
,
  -M_{12}[\tau_1]+M_{23}[\tau_3]
 ,
 - M_{13}[\tau_1]-M_{23}[\tau_2]
 \right)\,,
 \end{equation}
(cf.~Definition \ref{defn:tanderdis}).
\end{definition}
 Then $b_{\Omega,tang}$ is a tangential operator just as the tangential derivatives, in the sense that if $\tau\in C^1(\partial\Omega)$ and if $\tilde{\tau}$ is a function of class $C^1$ that is defined in an open neighborhood of $\partial\Omega$ and that equals $\tau$ on $\partial\Omega$, then $b_{\Omega,tang}[\tau]$ depends only on the values of $\tilde{\tau}$ on $\partial\Omega$, \textit{i.e.}, only on the values of $\tau$. 
\begin{lemma}\label{lem:comtc1fud}
 Let $\Omega$ be an open  subset of ${\mathbb{R}}^3$ of class $C^{1,\alpha}$.  Let $a\in C^{0,\alpha}(\partial\Omega, {\mathbb{C}}^3)$. Then the following equalities hold true
\begin{eqnarray}\label{lem:comtc1fud1}
 \langle b_{\Omega,tang}[a],b\rangle=\int_{\partial\Omega}a\cdot b_{\Omega,tang}[b]\,d\sigma
 \qquad\forall b\in C^{1,\alpha}(\partial\Omega, {\mathbb{C}}^3)\,,
 \\  \label{lem:comtc1fud2}
 \langle b_{\Omega,tang}[a],\phi\rangle=-\int_{\partial\Omega} a\bar{\wedge} (\nu_\Omega\bar{\wedge}{\mathrm{grad}}_{\partial\Omega}\phi)\,d\sigma
 \qquad\forall \phi\in C^{1,\alpha}(\partial\Omega, {\mathbb{C}})\,.
\end{eqnarray}
   \end{lemma}
 {\bf Proof.} Let $\beta\in ]0,\alpha[$. By \cite[Lem.~A.25]{La24b}, there exists a sequence $\{a_j\}_{j\in {\mathbb{N}}}$ in $C^{1,\alpha}(\partial\Omega, {\mathbb{C}}^3)$ such that converges to $a$ in the $C^{0,\beta}(\partial\Omega, {\mathbb{C}}^3)$-norm and that is bounded in $C^{0,\alpha}(\partial\Omega, {\mathbb{C}}^3)$. Then \cite[Prop.~5.13]{La26b}  implies that the sequence 
 $\{b_{\Omega,tang}[a_j]\}_{ j\in {\mathbb{N}} }$ converges to $b_{\Omega,tang}[a]$ in $V^{-1,\beta}(\partial\Omega, {\mathbb{C}}^3)$. Then  the continuity of the canonical duality pairing between $V^{-1,\beta}(\partial\Omega, {\mathbb{C}}^3)$ and $C^{1,\beta}(\partial\Omega, {\mathbb{C}}^3)$ and Lemma \ref{lem:comtc1fu} (i)  imply that
 \begin{eqnarray*} 
\lefteqn{
\langle b_{\Omega,tang}[a],b\rangle=\lim_{j\to\infty}\langle b_{\Omega,tang}[a_j],b\rangle
=\lim_{j\to\infty}\int_{\partial\Omega}b_{\Omega,tang}[a_j]\cdot b\,d\sigma
}
\\ \nonumber
&&\qquad\qquad 
=\lim_{j\to\infty}\int_{\partial\Omega}a_j\cdot b_{\Omega,tang}[b]\,d\sigma
=
\int_{\partial\Omega}a\cdot b_{\Omega,tang}[b]\,d\sigma\,,
\end{eqnarray*}
 for all $b\in C^{1,\alpha}(\partial\Omega, {\mathbb{C}}^3)$. 
Similarly,  the continuity of the canonical duality pairing between $V^{-1,\beta}(\partial\Omega, {\mathbb{C}}^3)$ and $C^{1,\beta}(\partial\Omega, {\mathbb{C}})$ and Lemma \ref{lem:comtc1fu} (ii)  imply that
\begin{eqnarray*} 
\lefteqn{
\langle b_{\Omega,tang}[a],\phi\rangle=\lim_{j\to\infty}\langle b_{\Omega,tang}[a_j],\phi\rangle
=\lim_{j\to\infty}\int_{\partial\Omega}b_{\Omega,tang}[a_j]\phi\,d\sigma
}
\\ \nonumber
&&\qquad\qquad 
=-\int_{\partial\Omega}
a_j\bar{\wedge} (\nu_\Omega \bar{\wedge} {\mathrm{grad}}_{\partial\Omega}\phi)\,d\sigma
=-
\int_{\partial\Omega}
a\bar{\wedge} (\nu_\Omega \bar{\wedge} {\mathrm{grad}}_{\partial\Omega}\phi)\,d\sigma \,,
\end{eqnarray*}
for all $\phi\in C^{1,\alpha}(\partial\Omega, {\mathbb{C}})$. 
\hfill  $\Box$ 

\vspace{\baselineskip}

Then we have the following Lemma.
\begin{lemma}\label{lem:tnopsnl}
 Let $\alpha\in]0,1]$. Let $\Omega$ be a bounded open  subset of 
 ${\mathbb{R}}^3$ of class $C^{1,\alpha}$. Let $\lambda\in {\mathbb{C}}$.  Let $S_{3,\lambda}$ be a fundamental solution 
of the operator $\Delta+\lambda$. Let $a\in C^{0,\alpha}(\partial\Omega,{\mathbb{C}}^3)$. Then the following equality holds
\begin{eqnarray}\label{lem:tnopsnl1}
\lefteqn{
\int_{\partial\Omega}\frac{\partial}{\partial\nu_{\Omega,y}}
\left(S_{3,\lambda} (x-y)\right)  a(y)\,d\sigma_y
+\langle b_{\Omega,tang}[a](y),S_{3,\lambda} (x-y)\rangle
}
\\ \nonumber
&&\qquad\qquad\qquad\qquad 
=
{\mathrm{curl}}\int_{\partial\Omega}S_{3,\lambda} (x-y)\nu_\Omega(y)\bar{\wedge}a(y)\,d\sigma_y 
\\ \nonumber
&&\qquad\qquad\qquad\qquad\quad 
-D_x\int_{\partial\Omega}S_{3,\lambda} (x-y)\nu_\Omega(y)\cdot a(y)\,d\sigma_y
\,,
\end{eqnarray}
for all $x\in{\mathbb{R}}^3\setminus(\partial\Omega)$  (cf.~Definition \ref{defn:tanopt} of $b_{\Omega,tang}$).
\end{lemma}
{\bf Proof.} Let $x\in{\mathbb{R}}^3\setminus(\partial\Omega)$. 
The classical differentiation theorem for integrals depending on a parameter,  the formula for the curl of a product of a scalar function and of a vector valued function, the elementary formula for a double vector product (cf.~\textit{e.g.}, Kirsch and Hettlich \cite[(A.2) p.~313, (A.7) p.~314]{KiHe15})
and formula (\ref{lem:comtc1fud2}) 
  imply that
 \begin{eqnarray*} 
\lefteqn{
{\rm curl}\int_{\partial\Omega}S_{3,\lambda} (x-y)\nu_\Omega(y)\bar{\wedge}a(y)\,d\sigma_y
-D_x\int_{\partial\Omega}S_{3,\lambda} (x-y)\nu_\Omega(y)\cdot a(y)\,d\sigma_y
}
\\ \nonumber
&&  
= \int_{\partial\Omega}\nabla_xS_{3,\lambda}(x-y)\bar{\wedge} (\nu_\Omega(y)\bar{\wedge}a(y)) \,d\sigma_y
- \int_{\partial\Omega}\nabla_{x}S_{3,\lambda} (x-y) \nu_\Omega(y)\cdot a(y)\,d\sigma_y
\\ \nonumber
&&  
= \int_{\partial\Omega}
\biggl[-\left(\nabla_xS_{3,\lambda}(x-y)\cdot \nu_\Omega(y)\right)a(y)
\\ \nonumber
&&\quad 
+\left(\nabla_xS_{3,\lambda}(x-y)\cdot  a(y)\right) \nu_\Omega(y)
\biggr]\,d\sigma_y
 - \int_{\partial\Omega}\nabla_{x}S_{3,\lambda} (x-y) \nu_\Omega(y)\cdot a(y)\,d\sigma_y
\\ \nonumber
&& 
= \int_{\partial\Omega}\frac{\partial}{\partial\nu_{\Omega,y}}\left(S_{3,\lambda} (x-y)\right)  a(y)\,d\sigma_y
+\int_{\partial\Omega}
a(y)\bar{\wedge}
\left(\nu_\Omega(y)\bar{\wedge}\nabla_{x}S_{3,\lambda} (x-y)\right)\,d\sigma_y
\\ \nonumber
&& 
= \int_{\partial\Omega}\frac{\partial}{\partial\nu_{\Omega,y}}\left(S_{3,\lambda} (x-y)\right)  a(y)\,d\sigma_y
-\int_{\partial\Omega}
a(y)\bar{\wedge}
\left(\nu_\Omega(y)\bar{\wedge}\nabla_{y}\left(S_{3,\lambda} (x-y)\right)\right)\,d\sigma_y
\\ \nonumber
&& 
= \int_{\partial\Omega}\frac{\partial}{\partial\nu_{\Omega,y}}\left(S_{3,\lambda} (x-y)\right)  a(y)\,d\sigma_y
\\ \nonumber
&&\quad 
-\int_{\partial\Omega}
a(y)\bar{\wedge}
\left(\nu_\Omega(y)\bar{\wedge}{\mathrm{grad}}_{\partial\Omega,y}\left(S_{3,\lambda} (x-y)\right)\right)\,d\sigma_y
\\ \nonumber
&& 
= \int_{\partial\Omega}\frac{\partial}{\partial\nu_{\Omega,y}}
\left(S_{3,\lambda} (x-y)\right)  a(y)\,d\sigma_y
+\langle b_{\Omega,tang}[a](y),S_{3,\lambda} (x-y)\rangle\,.
\end{eqnarray*}

\hfill  $\Box$ 

\vspace{\baselineskip}

\section{Another distributional form of the second Green Identitiy 
 for vector valued H\"{o}lder continuous functions}\label{sec:disegrid}

We now turn to prove   another distributional form of the second vector Green Identity by exploiting  the scalar distributional second Green Identity of \cite[Thm.~8.1]{La25b}.
 \begin{theorem}[of the second vector Green Identity]\label{thm:sevegriddis0a1a}
 Let $\alpha\in]0,1[$. Let $\Omega$ be a bounded open  subset of ${\mathbb{R}}^n$ of class $C^{1,\alpha}$. 
Let $a\in C^{0,\alpha}(\overline{\Omega},{\mathbb{C}}^n)_\Delta$. Then the following statements hold
\begin{enumerate}
\item[(i)] If $b\in C^{1,\alpha}(\overline{\Omega},{\mathbb{C}}^n)_\Delta$, then
\begin{equation}\label{thm:sevegriddis0a1a1}
\langle E^\sharp_\Omega[\Delta a],b\rangle -\int_\Omega a\cdot\Delta b\,dx=
\langle \frac{\partial a}{\partial\nu_\Omega},b\rangle -\int_{\partial\Omega}a\cdot\frac{\partial b}{\partial\nu_\Omega}\,d\sigma\,.
\end{equation}
If we also assume that $n=3$, then we also have
\begin{eqnarray}\label{thm:sevegriddis0a1a2}
\lefteqn{
\langle E^\sharp_\Omega[\Delta a],b\rangle -\int_\Omega a\cdot\Delta b\,dx
}
\\ \nonumber
&&\ 
=
\langle \frac{\partial a}{\partial\nu_\Omega}+b_{\Omega,tang}[a],b\rangle 
-\int_{\partial\Omega}a\cdot \left(\frac{\partial b}{\partial\nu_\Omega}+b_{\Omega,tang}[b]\right)\,d\sigma\,,
\end{eqnarray}
(cf.~Definition \ref{defn:tanopt} of $b_{\Omega,tang}$).
\item[(ii)] If $\phi\in C^{1,\alpha}(\overline{\Omega},{\mathbb{C}})_\Delta$, then
\begin{equation}\label{thm:sevegriddis0a1a3}
\langle E^\sharp_\Omega[\Delta a],\phi\rangle -\int_\Omega a \Delta \phi\,dx=
\langle \frac{\partial a}{\partial\nu_\Omega},\phi\rangle -\int_{\partial\Omega}a \frac{\partial \phi}{\partial\nu_\Omega}\,d\sigma\,.
\end{equation}
If we also assume that $n=3$, then we also have
\begin{eqnarray}\label{thm:sevegriddis0a1a4}
\lefteqn{
\langle E^\sharp_\Omega[\Delta a],\phi\rangle -\int_\Omega a\Delta \phi\,dx
}
\\ \nonumber
&&\qquad 
=
\langle \frac{\partial a}{\partial\nu_\Omega}+b_{\Omega,tang}[a],\phi\rangle 
-\int_{\partial\Omega}a \frac{\partial\phi}{\partial\nu_\Omega} 
-
a\bar{\wedge} (\nu_\Omega \bar{\wedge} {\mathrm{grad}}_{\partial\Omega}\phi)\,d\sigma\,.
\end{eqnarray}
\end{enumerate}
\end{theorem}
{\bf Proof.}  (i) By applying the scalar distributional Green Identity of \cite[Thm.~8.1]{La25b} to the components of $a$ and $b$, we obtain
\[
\sum_{j=1}^n\langle E^\sharp_\Omega[\Delta a_j],b_j\rangle -\sum_{j=1}^n\int_\Omega a_j\Delta b_j\,dx=
\sum_{j=1}^n\langle \frac{\partial a_j}{\partial\nu_\Omega},b_j\rangle -\sum_{j=1}^n\int_{\partial\Omega}a_j\frac{\partial b_j}{\partial\nu_\Omega}\,d\sigma\,,
\]
 and thus formula (\ref{thm:sevegriddis0a1a1}) holds true. Formula (\ref{thm:sevegriddis0a1a2}) is an immediate consequence of formula (\ref{thm:sevegriddis0a1a1}) and of equality (\ref{lem:comtc1fud1}) that holds for $n=3$.

 (ii) By applying the scalar distributional Green Identity of \cite[Thm.~8.1]{La25b} to the components of $a$ and $\phi$, we obtain
\[
 \langle E^\sharp_\Omega[\Delta a_j],\phi\rangle - \int_\Omega a_j\Delta \phi\,dx=
 \langle \frac{\partial a_j}{\partial\nu_\Omega},\phi\rangle - \int_{\partial\Omega}a_j\frac{\partial \phi}{\partial\nu_\Omega}\,d\sigma\,,
\]
for all $j\in \{1,\dots,n\}$ 
 and thus formula (\ref{thm:sevegriddis0a1a3}) holds true. Formula (\ref{thm:sevegriddis0a1a4}) is an immediate consequence of formula (\ref{thm:sevegriddis0a1a3}) and of equality (\ref{lem:comtc1fud2}) that holds for $n=3$.\hfill  $\Box$ 

\vspace{\baselineskip}

  \section{A distributional form of the third  Green Identitiy 
 for vector valued H\"{o}lder continuous functions}\label{sec:difisegrid}

We now turn to prove   a distributional form of the third vector Green Identity by exploiting  the scalar distributional third Green Identity of \cite[Thm.~8.4]{La25b}. 
For the classical form of the same identity, we refer to Colton and Kress \cite[Thm.~4.11]{CoKr92}.
\begin{theorem}[of the third vector Green Identity]\label{thm:dthirdgreenhv}
Let $\alpha\in]0,1[$.  Let $\Omega$ be a bounded open  subset of ${\mathbb{R}}^n$ of class $C^{1,\alpha}$. Let $\lambda\in {\mathbb{C}}$.  Let $S_{n,\lambda}$ be a fundamental solution 
of the operator $\Delta+\lambda$. If $a\in C^{0,\alpha}(\overline{\Omega},{\mathbb{C}}^n)_\Delta $, then the following statements hold, where $\frac{\partial a}{\partial\nu_{\Omega}}$ denotes the distributional normal derivative  of \cite[Prop.~5.15]{La24c}
and the symbol ${\mathcal{P}}_\Omega^+[S_{n, \lambda },E^\sharp_\Omega[\Delta a+\lambda a]]$ denotes the distributional volume potential of $E^\sharp_\Omega[\Delta a+\lambda a]$ as in Definition \ref{defn:dvpsl} (see also (\ref{prop:dvpsl3})).
\begin{enumerate}
\item[(i)]
\begin{eqnarray}
\label{thm:dthirdgreenhv1}
\lefteqn{
a(x)={\mathcal{P}}_\Omega^+[S_{ \lambda },E^\sharp_\Omega[\Delta a+\lambda a]](x)
}
\\ \nonumber
&& 
+\int_{\partial\Omega}
a(y)\frac{\partial}{\partial\nu_{\Omega,y} }\left(S_{n,\lambda} (x-y)\right)\,d\sigma_{y}
-\langle \frac{\partial a}{\partial\nu_{\Omega}}(y),S_{n,\lambda} (x-y)\rangle 
\\ \nonumber
&&\qquad\qquad\qquad\qquad\qquad\qquad\qquad 
  \forall x\in\Omega\,,
\\ \label{thm:dthirdgreenhv1a}
\lefteqn{
0={\mathcal{P}}_\Omega^-[S_{ \lambda },E^\sharp_\Omega[\Delta a+\lambda a]](x)
}
\\ \nonumber
&&    
+\int_{\partial\Omega}
a(y)\frac{\partial}{\partial\nu_{\Omega,y} }\left(S_{n,\lambda} (x-y)\right)\,d\sigma_{y}
-\langle \frac{\partial a}{\partial\nu_{\Omega}}(y),S_{n,\lambda} (x-y)\rangle 
\\ \nonumber
&&\qquad\qquad\qquad\qquad\qquad\qquad\qquad 
 \forall x\in\Omega^-\,.
\end{eqnarray}
\item[(ii)] If $\Delta a+\lambda a=0$ in $\Omega$, then
\begin{equation}\label{thm:dthirdgreenhv2}
\int_{\partial\Omega}
a(y)\frac{\partial}{\partial\nu_{\Omega,y} }S_{n,\lambda} (x-y)
\,d\sigma_{y}-\langle \frac{\partial a}{\partial\nu_{\Omega}}(y),S_{n,\lambda} (x-y)\rangle 
=
\left\{
\begin{array}{ll}
a(x) & {\text{if}}\ x\in\Omega\,,
\\
0 & {\text{if}}\ x\in  \Omega^-\,.
\end{array}\right.
\end{equation}
\item[(iii)] If we also assume that $n=3$, then we also have
\begin{eqnarray}\label{thm:dthirdgreenhv3}
\lefteqn{
 \int_{\partial\Omega}
a(y)\frac{\partial}{\partial\nu_{\Omega,y} }S_{3,\lambda} (x-y)
\,d\sigma_{y}
-
\langle \frac{\partial a}{\partial\nu_{\Omega}}(y),S_{3,\lambda} (x-y)\rangle 
}
\\ \nonumber
&&\qquad 
=
{\rm curl}\int_{\partial\Omega}S_{3,\lambda} (x-y)\nu_\Omega(y)\bar{\wedge}a(y)\,d\sigma_y
\\ \nonumber
&&  \qquad\quad
-D_x\int_{\partial\Omega}S_{3,\lambda} (x-y)\nu_\Omega(y)\cdot a(y)\,d\sigma_y
\\ \nonumber
&&  \qquad\quad
-
\langle\frac{\partial a}{\partial\nu_\Omega}(y)+b_{\Omega,tang}[a](y),S_{3,\lambda} (x-y)\rangle
\quad\forall x\in{\mathbb{R}}^3\setminus(\partial\Omega)\,, 
\end{eqnarray}
(cf.~Definition \ref{defn:tanopt} of $b_{\Omega,tang}$).
\end{enumerate}
\end{theorem}
 {\bf Proof.} The formulas of statements (i) and (ii) follow by applying the corresponding formulas of \cite[Thm.~8.4]{La25b} to each component of $a$.
 We now turn to prove statement (iii). Let $x\in {\mathbb{R}}^3\setminus(\partial\Omega)$. Then Lemma \ref{lem:tnopsnl} implies that
 \begin{eqnarray*} 
\lefteqn{
{\rm curl}\int_{\partial\Omega}S_{3,\lambda} (x-y)\nu_\Omega(y)\bar{\wedge}a(y)\,d\sigma_y 
-D_x\int_{\partial\Omega}S_{3,\lambda} (x-y)\nu_\Omega(y)\cdot a(y)\,d\sigma_y
}
\\ \nonumber
&& 
= \int_{\partial\Omega}\frac{\partial}{\partial\nu_{\Omega,y}}
\left(S_{3,\lambda} (x-y)\right)  a(y)\,d\sigma_y
+\langle b_{\Omega,tang}[a](y),S_{3,\lambda} (x-y)\rangle
\\ \nonumber
&& 
= \int_{\partial\Omega}\frac{\partial}{\partial\nu_{\Omega,y}}
\left(S_{3,\lambda} (x-y)\right)  a(y)\,d\sigma_y
-\langle \frac{\partial a}{\partial\nu_\Omega  }(y),S_{3,\lambda} (x-y)\rangle
\\ \nonumber
&& \quad
+\langle \frac{\partial a}{\partial\nu_\Omega  }(y)+b_{\Omega,tang}[a],S_{3,\lambda} (x-y)\rangle\,,
\end{eqnarray*}
and thus the proof is complete. \hfill  $\Box$ 

\vspace{\baselineskip}

We now look at the exterior of $\Omega$. Let $k\in {\mathbb{C}}\setminus]-\infty,0]$, ${\mathrm{Im}}\, k\geq 0$. As well known in scattering theory, a function $u$ of class $C^1$ in the complement of a compact subset of ${\mathbb{R}}^{n}$ satisfies the Bohr-Sommerfeld outgoing $k$-radiation condition  provided that
\begin{equation}
\label{eq:rad1}
\lim_{x\to\infty}|x|^{\frac{n-1}{2}}(Du(x)\frac{x}{|x|}-iku(x))=0\,.
\end{equation}
Then we set 
\begin{equation}\label{eq:sofura}
\tilde{S}_{n,k;r}(x)=C_n|x|^{-\frac{n-2}{2}}H^{(1)}_{ \frac{n-2}{2}}(k|x|)
\qquad\forall x\in {\mathbb{R}}^n\setminus\{0\}\,,
\end{equation}
where $H^{(1)}_{ \frac{n-2}{2}}$ is the first Hankel function,
\begin{equation}\label{eq:sofura1}
C_{n}\equiv\left\{
\begin{array}{ll}
\frac{	k^{ \frac{n-2}{2} } }{i4(2\pi)^{\frac{n-2}{2}}}
& {\text{if}}\ n\ {\text{is\ even}}\,,
\\
\frac{e^{  \frac{n-2}{2}  \log (k)}}{i4(2\pi)^{\frac{n-2}{2}}}
& {\text{if}}\ n\ {\text{is\ odd}}\,,
\end{array}
\right.
\end{equation}
and $\log$  denotes the principal branch of  the logarithm in $ {\mathbb{C}}\setminus]-\infty,0]$
(see \cite[\S 4]{La25b},  Mitrea \cite[(7.6.11), p.~266]{Mit18}, Mitrea, Mitrea and Mitrea \cite[(6.1.7), p.~882]{MitMitMit23}). Thus $\tilde{S}_{n,k;r}$ is the fundamental solution of 
$\Delta+k^2$ that satisfies the outgoing $k$-radiation condition  and  that is classically used in scattering theory. The subscript $r$ stands for `radiation'. In the specific case 
$n=3$, we have
\begin{equation}\label{eq:sofura3}
\tilde{S}_{3,k;r}(x)= -\frac{e^{-ik|x|}}{4\pi|x|} 
\qquad\forall x\in {\mathbb{R}}^3\setminus\{0\}\,.
\end{equation}
Then we turn to prove   a distributional form of the second vector Green Identity 
for solutions of the vector Helmholtz equation  in the exterior of $\Omega$ in case the components satisfy the outgoing radiation condition by exploiting  the scalar distributional second Green Identity of \cite[Thm.~8.18]{La25b}.
\begin{theorem}\label{thm:desecondgreenhv}
 Let  $\alpha\in]0,1[$. Let $\Omega$ be a bounded open subset of ${\mathbb{R}}^n$ of class $C^{1,\alpha}$. Let $k\in {\mathbb{C}}\setminus ]-\infty,0]$, ${\mathrm{Im}}\,k\geq 0$. Let  $a\in C^{0,\alpha}_{{\mathrm{loc}}	}(\overline{\Omega^-},{\mathbb{C}}^n)_\Delta$   satisfy the equation \begin{equation}
\label{thm:desecondgreenhv1a}
\Delta a+k^{2}a=0\qquad{\text{in}}\ \Omega^{-}\,.
\end{equation}
Let the components of $a$ satisfy the outgoing $k$-radiation condition.  
Then the following statements hold.
 \begin{enumerate}
\item[(i)] If $b\in C^{1,\alpha}_{{\mathrm{loc}}	}(\overline{\Omega^-},{\mathbb{C}}^n)_\Delta$ satisfies equation
\begin{equation}
\label{thm:desecondgreenhv1b}
\Delta b+k^{2}b=0\qquad{\text{in}}\ \Omega^{-}\,,
\end{equation}
and if the components of  $b$ satisfy the outgoing $k$-radiation condition, then 
\begin{equation}
\label{thm:desecondgreenhv2b}
\langle \frac{\partial a}{\partial\nu_{\Omega^-}},b\rangle-
 \int_{\partial\Omega}a\cdot\frac{\partial b}{\partial\nu_{\Omega^-}} \,d\sigma=0\,.
\end{equation}
If we also assume that $n=3$, then we also have
\begin{equation}
\label{thm:desecondgreenhv2bb}
\langle \frac{\partial a}{\partial\nu_{\Omega^-}}-b_{\Omega,tang}[a],b\rangle-
 \int_{\partial\Omega}a\cdot\left(\frac{\partial b}{\partial\nu_{\Omega^-}} -b_{\Omega,tang}[b]\right)\,d\sigma=0\,,
\end{equation}
(cf.~Definition \ref{defn:tanopt} of $b_{\Omega,tang}$).
\item[(ii)] If $\phi\in C^{1,\alpha}_{{\mathrm{loc}}	}(\overline{\Omega^-},{\mathbb{C}})_\Delta$ satisfies equation
\begin{equation}
\label{thm:desecondgreenhv1p}
\Delta \phi+k^{2}\phi=0\qquad{\text{in}}\ \Omega^{-}\,,
\end{equation}
and the outgoing $k$-radiation condition, then 
\begin{equation}
\label{thm:desecondgreenhv2p}
\langle \frac{\partial a}{\partial\nu_{\Omega^-}},\phi\rangle-
  \int_{\partial\Omega}a\frac{\partial \phi}{\partial\nu_{\Omega^-}} \,d\sigma=0\,.
\end{equation}
If we also assume that $n=3$, then we also have
\begin{equation}
\label{thm:desecondgreenhv2pp}
\langle \frac{\partial a}{\partial\nu_{\Omega^-}}-b_{\Omega,tang}[a],\phi\rangle 
-\int_{\partial\Omega}a \frac{\partial\phi}{\partial\nu_{\Omega^-}} 
-
a\bar{\wedge} (\nu_{\Omega^-} \bar{\wedge} {\mathrm{grad}}_{\partial\Omega}\phi)\,d\sigma=0\,.
\end{equation}
\end{enumerate}
\end{theorem}
{\bf Proof.} By applying the scalar distributional Green Identity of \cite[Thm.~8.18]{La25b} to the components of $a$ and $b$, we obtain
\[
 \sum_{j=1}^n\langle \frac{\partial a_j}{\partial\nu_{\Omega^-}},b_j\rangle -\sum_{j=1}^n\int_{\partial\Omega}a_j\frac{\partial b_j}{\partial\nu_{\Omega^-}}\,d\sigma=0\,,
\]
 and thus formula (\ref{thm:desecondgreenhv2b}) holds true. Formula (\ref{thm:desecondgreenhv2bb}) is an immediate consequence of formula (\ref{thm:desecondgreenhv2b}) and of equality (\ref{lem:comtc1fud1}) that holds for $n=3$.
 
 (ii) By applying the scalar distributional Green Identity of \cite[Thm.~8.18]{La25b} to the components of $a$ and $\phi$, we obtain
\[
 \langle \frac{\partial a_j}{\partial\nu_{\Omega^-}},\phi\rangle - \int_{\partial\Omega}a_j\frac{\partial \phi}{\partial\nu_{\Omega^-}}\,d\sigma=0\,,
\]
for all $j\in \{1,\dots,n\}$    and thus formula (\ref{thm:desecondgreenhv2p}) holds true. Formula (\ref{thm:desecondgreenhv2pp}) is an immediate consequence of formula (\ref{thm:desecondgreenhv2p}) and of equality (\ref{lem:comtc1fud2}) that holds for $n=3$.
\hfill  $\Box$ 

\vspace{\baselineskip}

We now turn to prove   a distributional form of the third vector Green Identity for solutions of the vector Helmholtz equation  in the exterior of $\Omega$ in case the components satisfy the outgoing radiation condition by exploiting  the scalar distributional third Green Identity of
 \cite[Thm.~8.24]{La25b}.
 \begin{theorem}\label{thm:dethirdgreenhv}
Let  $\alpha\in]0,1[$. Let $\Omega$ be a bounded open subset of ${\mathbb{R}}^n$ of class $C^{1,\alpha}$. Let $k\in {\mathbb{C}}\setminus ]-\infty,0]$, ${\mathrm{Im}}\,k\geq 0$.  If $a\in C^{0,\alpha}_{ {\mathrm{loc}} }(\overline{\Omega^-}, {\mathbb{C}}^n)_\Delta $ and if the components of  $a$
satisfy the outgoing $k$-radiation condition and the equation
\[
\Delta a+k^2 a=0\qquad\text{in}\ \Omega^-\,,
\]
then
\begin{eqnarray}
\label{thm:dethirdgreenhv1}
\lefteqn{
\int_{\partial\Omega}
a(y)\frac{\partial}{\partial\nu_{\Omega^-,y} }\left(\tilde{S}_{n,k;r}(x-y)\right)
\,d\sigma_{y}-\langle \frac{\partial a}{\partial\nu_{\Omega^-}}(y),\tilde{S}_{n,k;r} (x-y)\rangle 
}
\\ \nonumber
&&\qquad\qquad\qquad\qquad\qquad\qquad\qquad\qquad\qquad
=
\left\{
\begin{array}{ll}
0 & {\text{if}}\ x\in  \Omega
\,,
\\
 a(x) & {\text{if}}\ x\in\Omega^-\,,
\end{array}\right.
\end{eqnarray}
where $\frac{\partial a}{\partial\nu_{\Omega^-}}$ denotes the distributional normal derivative of \cite[Defn.~3.1]{La25}. If we also assume that $n=3$, then we also have
\begin{eqnarray}\label{thm:dethirdgreenhv3}
\lefteqn{
 \int_{\partial\Omega}
a(y)\frac{\partial}{\partial\nu_{\Omega^-,y} }\tilde{S}_{3,k;r} (x-y)
\,d\sigma_{y}
-
\langle \frac{\partial a}{\partial\nu_{\Omega^-}}(y),\tilde{S}_{3,k;r} (x-y)\rangle 
}
\\ \nonumber
&&\qquad 
=
{\rm curl}\int_{\partial\Omega}\tilde{S}_{3,k;r} (x-y)\nu_{\Omega^-}(y)\bar{\wedge}a(y)\,d\sigma_y
\\ \nonumber
&& \qquad\qquad\quad
-D_x\int_{\partial\Omega}\tilde{S}_{3,k;r} (x-y)\nu_{\Omega^-}(y)\cdot a(y)\,d\sigma_y
\\ \nonumber
&& \qquad\qquad\quad
-
\langle\frac{\partial a}{\partial\nu_{\Omega^-}}(y)-b_{\Omega,tang}[a](y),\tilde{S}_{3,k;r} (x-y)\rangle
\,,
\end{eqnarray}
for all $x\in{\mathbb{R}}^3\setminus(\partial\Omega)$
(cf.~Definition \ref{defn:tanopt} of $b_{\Omega,tang}$).
 \end{theorem}
{\bf Proof.} Formula (\ref{thm:dethirdgreenhv1}) follows by applying the corresponding formula  of \cite[Thm.~8.24]{La25b} to each component of $a$.
We now turn to prove   formula (\ref{thm:dethirdgreenhv3}). Let $x\in {\mathbb{R}}^3\setminus(\partial\Omega)$. Then Lemma \ref{lem:tnopsnl} implies that
 \begin{eqnarray*} 
\lefteqn{
{\rm curl}\int_{\partial\Omega}\tilde{S}_{3,k;r} (x-y)\nu_{\Omega^-}(y)\bar{\wedge}a(y)\,d\sigma_y
-D_x\int_{\partial\Omega}\tilde{S}_{3,k;r} (x-y)\nu_{\Omega^-}(y)\cdot a(y)\,d\sigma_y
}
\\ \nonumber
&& \quad
= \int_{\partial\Omega}\frac{\partial}{\partial\nu_{\Omega^-,y}}
\left(\tilde{S}_{3,k;r}(x-y)\right)  a(y)\,d\sigma_y
+\langle -b_{\Omega,tang}[a](y),\tilde{S}_{3,k;r} (x-y)\rangle
\\ \nonumber
&& \quad
= \int_{\partial\Omega}\frac{\partial}{\partial\nu_{\Omega^-,y}}
\left(\tilde{S}_{3,k;r} (x-y)\right)  a(y)\,d\sigma_y
-\langle \frac{\partial a}{\partial\nu_{\Omega^-}  }(y),\tilde{S}_{3,k;r} (x-y)\rangle
\\ \nonumber
&&\quad\quad
+\langle \frac{\partial a}{\partial\nu_{\Omega^-}  }(y)-b_{\Omega,tang}[a],\tilde{S}_{3,k;r} (x-y)\rangle\,,
\end{eqnarray*}
and thus the proof is complete.\hfill  $\Box$ 

\vspace{\baselineskip}

 \noindent
{\bf Acknowledgement}
The author  acknowledges  the support of the Gruppo Nazionale per l'Analisi Matematica, la Probabilit\`a e le loro Applicazioni (GNAMPA) of the Istituto Nazionale di Alta Matematica (INdAM).
 
%
 


\begin{thebibliography}{11}

\bibitem{CoKr92}
 D.~Colton and R.~Kress, {\em Integral equation methods in scattering theory}, Krieger Publ.~Co., Malabar, Florida, 1992.
 
  
 \bibitem{DaLaMu21}
M. Dalla Riva, M.~Lanza de Cristoforis, and P.~Musolino, {\em Singularly Perturbed Boundary Value Problems. A Functional Analytic Approach}.  Springer, Cham,  2021.

 

\bibitem{DoLa17}
F.~Dondi and M.~Lanza de Cristoforis, {\em  Regularizing properties
 of the double layer potential
of  second order elliptic differential operators},   Mem. Differ. Equ.
Math. Phys. 71 (2017), 69--110.

 
\bibitem{Fo99}
G.B.~Folland. {\em Real analysis. Modern techniques and their applications} Second edition. John Wiley \& Sons, Inc., New York, 1999.  


 
\bibitem{KiHe15}
A.~Kirsch and F.~Hettlich, {\em The mathematical theory of time-harmonic Maxwell's equations}, 
Appl. Math. Sci., 190 Springer, Cham, 2015.

 






 
\bibitem{La23b}
M.~Lanza de Cristoforis,  {\em On the tangential gradient of the kernel of the double layer potential},    Complex Variables and Elliptic Equations, {\bf 70} No.~3 (2024), 369--398.

\bibitem{La23c}
M.~Lanza de Cristoforis, {\em Continuity  of the double layer potential
of a second order elliptic differential operator 
 in Schauder spaces on the boundary}, J. Math. Sci.,  {\bf  280}  pp.~234--261, (2024). 

 
\bibitem{La24b}
M.~Lanza de Cristoforis. {\em A nonvariational form of the Neumann problem for H\"{o}lder continuous harmonic functions},  J.~Differential Equations,  {\bf 424} (2025) 263--329. 
   

   
   \bibitem{La24c}
M.~Lanza de Cristoforis, {\em A nonvariational form of the Neumann  problem for the Poisson equation},   Complex Var. Elliptic Equ.,  {\bf 71} (2026),  526--557. 


 

 

\bibitem{La25}
 M.~Lanza de Cristoforis, {\em A  uniqueness theorem  for nonvariational solutions of the
Helmholtz equation},  Applicable Analysis, {\bf 105} (7) (2026),   1473--1499.

 



\bibitem{La25a}
 M.~Lanza de Cristoforis. {\em   A nonvariational form of the acoustic single layer potential}, Commun. Pure Appl. Anal. 26 (2026), 217–243.

 

\bibitem{La25b}
 M.~Lanza de Cristoforis. {\em   A nonvariational Neumann problem for the Helmholtz equation},  Annali di Matematica Pura ed Applicata  (1923 -), {\bf  205} (2026),   591--633.
 
 
 \bibitem{La26b}
 M.~Lanza de Cristoforis. {\em A Helmholtz-Weyl decomposition for H\"{o}lder spaces. A nonvariational approach}, preprint, 2026.  http://arxiv.org/abs/2609.18241 
 
 
 

 
 \bibitem{Mit18}
D.~Mitrea, {\em Distributions, partial differential equations, and harmonic analysis}. Second edition Universitext. Springer, New York, 2018.
 

 

\bibitem{MitMitMit23}
D.~Mitrea, I.~Mitrea and M.~Mitrea, {\em Geometric harmonic analysis III. Integral representations, Calder\'{o}n-Zygmund theory, Fatou theorems, and applications to scattering.} Dev. Math., 74
Springer, Cham, 2023.



 


  




 
 
  

\end{thebibliography}
\end{document}